\documentclass[11pt]{article}
\usepackage[a4paper,left=28mm,right=28mm,top=27mm,bottom=26mm]{geometry}
\usepackage{amsmath,amssymb,amsthm,mathtools,booktabs,hyperref}
\usepackage{fancyhdr}
\usepackage{fvextra}
\newtheorem{theorem}{Theorem}[section]
\newtheorem{lemma}[theorem]{Lemma}
\newtheorem{proposition}[theorem]{Proposition}
\newtheorem{corollary}[theorem]{Corollary}
\theoremstyle{remark}\newtheorem{remark}[theorem]{Remark}
\newcommand{\Z}{\mathbb Z}\newcommand{\N}{\mathbb N}\newcommand{\lc}{\operatorname{lc}}
\title{Exact Rational Representations of Catalan Triangle Moments}
\author{Pedro J. Miana\thanks{Corresponding author: Pedro J. Miana (\texttt{pjmiana@unizar.es}).} \and Tony Newton \and Natalia Romero}
\begin{document}
\maketitle
\begin{abstract}
We resolve three polynomiality conjectures formulated in 2010 concerning weighted quadratic moments of two Catalan triangles. A common framework based on complete homogeneous symmetric polynomials unifies the factorial expansions of the even and odd moments. For the even moments, a telescoping identity yields constructive recurrences for the integer numerator polynomials, their exact degrees and leading coefficients, and a half-integer shift relating the two triangles. For the odd moments, a difference operator on the integer and half-integer lattices, combined with central factorial and parameter-dependent Newton expansions, provides explicit rational representations. The minimal denominators of all four families are expressed in terms of a single family of polynomials. We determine the exact $2$-adic valuations of the even-moment residues and show that their signs need not be positive. In contrast, all poles of the normalized odd moments are simple and have strictly positive residues.
\end{abstract}
\section{Introduction}
The Catalan numbers
\[
 C_n=\frac{1}{n+1}\binom{2n}{n},\qquad n\geq 0,
\]
constitute one of the most prominent and extensively studied sequences in enumerative combinatorics. They arise naturally in a wide variety of counting problems, including Dyck paths, triangulations of convex polygons, rooted binary trees and noncrossing partitions. Their numerous combinatorial interpretations, algebraic identities and applications are extensively documented in the monographs \cite{Stanley,Stanley15,Koshy}. Several triangular arrays refine the classical Catalan sequence. We consider the following two Catalan triangles, previously studied in \cite{MR}:
\[
 B_{n,p}=\frac{p}{n}\binom{2n}{n-p},\quad n\ge1,\quad 1\le p\le n,\qquad
 A_{n,p}=\frac{2p-1}{2n+1}\binom{2n+1}{n+1-p},\quad 1\le p\le n+1.
\]
The first triangle was introduced in \cite{Shapiro}. Both triangles are closely related to the classical Catalan numbers through the identities
\[
 B_{n,1}=C_n,\qquad A_{n,1}=C_n.
\]
In this paper, we investigate the algebraic and arithmetic structure of the quadratic moments associated with these two triangles. Define
\[
 \Omega_m(n)=\sum_{p=1}^n p^m B_{n,p}^2,\qquad
 \Psi_m(n)=\sum_{p=1}^{n+1}(2p-1)^m A_{n,p}^2.
\]
Following \cite{MR}, we also use the binomial moments
\[
 \Phi_m(n)=\sum_{p=1}^{n+1}(2p-1)^m\binom{2n+1}{n+1-p}^{\!2}.
\]
Thus $(2n+1)^2\Psi_m(n)=\Phi_{m+2}(n)$.
We take $n\ge1$ unless otherwise specified; the second triangle is also defined at $n=0$. Empty products are one. In \cite[Theorems 2 and 6]{MR}, rational representations of the even moments were established with integer numerator polynomials of degree at most $3m+1$. The conjectured degree is $2m$ \cite[Remarks 3 and 7]{MR}. A further conjecture \cite[Remark 11]{MR} proposes, for $m\ge3$, a representation of $\Psi_{2m+1}$ with numerator degree $2m-1$ after extracting $(n+1)C_n C_{n-1}$ and using denominator $\prod_{\ell=3}^m(2n-2\ell+3)$. We prove all three conjectures.

Related work includes the Catalan moment evaluations \cite{CC}, quadratic binomial moments \cite{Chu}, factors of binomial sums \cite{GZ}, and subsequent investigations of powers and products of Catalan triangle entries \cite{MOR,GL,MR20}. In particular, identities conjectured in \cite{MOR} were established in \cite{GL,Chu20}; transformations of well-poised hypergeometric series are used in \cite{Chu20} to study triple products. Centered binomial sums involving absolute values are treated in \cite{Brent16}, and more recent binomial moment formulas appear in \cite{CC26}.

The algebraic tools used below belong to the broader setting of finite differences, factorial bases and symbolic summation; standard references are \cite{Comtet,GKP,PWZ}. Our focus is the polynomial, rational and arithmetic structure of the four moment families, complementing these binomial evaluations.

The main contributions of this paper are organized around a common algebraic framework and two families of moment evaluations. Proposition~\ref{prop:four-families} identifies the coefficients $\alpha_{m,k}$, $\beta_{m,k}$, $\gamma_{m,k}$ and $\Sigma_{m,k}$ as specializations of complete homogeneous symmetric polynomials, providing their recurrences and a unified approach to the factorial expansions.

\medskip\noindent\emph{Even moments.} Theorem~\ref{thm:even} resolves the degree conjectures in \cite[Remarks 3 and 7]{MR}: the numerator polynomials $P_m$ and $Q_m$ have integer coefficients, exact degree $2m$ and leading coefficients $(2m+1)!!$ and $4^m(2m+1)!!$, respectively. They are related by the half-integer shift $Q_m(x)=4^mP_m(x+1/2)$. The constructive recurrence is based on Lemma~\ref{lem:even}. Corollary~\ref{cor:valuation}(i) proves that every factor of the denominator $D_m(x)=\prod_{j=1}^m(4x-2j-1)$ is necessary, by establishing a congruence modulo four. Part (ii) of the same corollary determines the exact $2$-adic valuations of the numerator evaluations at the poles and of the corresponding residues. Theorem~\ref{prop:even-expansion} provides an explicit central factorial expansion, from which Corollary~\ref{prop:even-residue} derives a finite residue formula. In particular, the residue at the largest pole is positive, whereas positivity of all residues fails in general.

\medskip\noindent\emph{Odd moments.} Theorem~\ref{thm:odd-integer} gives an explicit factorial expansion for $\Omega_{2m+1}$, determines the exact reduced denominator and the degree and leading coefficient of its integer numerator polynomial, and proves that every pole is simple with strictly positive residue. The difference operator in Lemma~\ref{lem:operator} provides a common method on the integer and half-integer lattices. For the odd moments $\Psi_{2m+1}$ of the second triangle, Proposition~\ref{prop:Y} and Lemma~\ref{lem:Newton} give complementary finite factorial expansions, whose equivalence follows by comparing their values at infinitely many positive integers. Theorem~\ref{thm:odd} identifies the exact reduced denominator of the normalized moments, determines the degree and leading coefficient of the integer numerator polynomial, and proves that all poles are simple and have strictly positive residues. Corollary~\ref{cor:remark11} resolves the polynomiality conjecture in \cite[Remark 11]{MR}, with numerator degree $2m-1$ and leading coefficient $4^m(m+1)!$ for $m\ge3$.

A further unifying feature is that the minimal denominators of all four normalized moment families are expressed, up to nonzero constant factors, through the same polynomials $D_m$. For the even moments these are $D_m(n)$ and $D_m(n+1/2)$; for the odd moments they are $D_{\lfloor m/2\rfloor}(n/2)$ and $D_{\kappa_m}(n/2)$, where $\kappa_m=\max\{0,\lfloor(m+1)/2\rfloor-1\}$. Their degrees give the exact numbers of simple poles. The contrast between the signs of the even- and odd-moment residues is a further distinction between the two cases.

The remainder of the paper is organized as follows: Section~\ref{sec:symmetric} develops the common symmetric-function framework, Section~\ref{sec:even} treats even moments, and Section~\ref{sec:odd} treats odd moments of both triangles. Section~\ref{sec:conclusions} discusses further questions. The appendix provides reproducible exact-arithmetic verification of selected identities.
\subsection*{Notation}
Throughout the paper, $\mathbb N=\{1,2,\ldots\}$ and $\mathbb N_0=\mathbb N\cup\{0\}$. We write $\mathbb Z$, $\mathbb Q$ and $\mathbb R$ for the integers, rational numbers and real numbers, respectively. For a ring $R$, $R[x]$ denotes the polynomial ring in $x$ over $R$, and $R[[v]]$ denotes the ring of formal power series in $v$. For a nonzero polynomial $P$, $\deg(P)$ and $\lc(P)$ denote its degree and leading coefficient, respectively.

For $n\in\mathbb N_0$, we use the falling factorial and generalized binomial coefficient
\[
 u^{\underline n}=\prod_{i=0}^{n-1}(u-i),\qquad
 \binom{u}{n}=\frac{u^{\underline n}}{n!},\qquad u\in\mathbb R.
\]
The falling factorial also equals $\Gamma(u+1)/\Gamma(u-n+1)$, with the quotient interpreted by analytic continuation at removable singularities. For nonnegative integer upper arguments, binomial coefficients outside their usual range are zero. Empty products equal one and empty sums equal zero. The odd double factorial is $(2n+1)!!=\prod_{j=0}^{n}(2j+1)$, with $(-1)!!=1$. The symbol $\lfloor x\rfloor$ denotes the greatest integer not exceeding $x$, and $[z^k]F(z)$ denotes the coefficient of $z^k$ in a power series $F(z)$.

For a nonzero rational number $u$, its $2$-adic valuation $v_2(u)$ is the unique integer $k\in\mathbb{Z}$ such that
\[
u=2^k\frac{a}{b},\qquad a,b\in\mathbb{Z}\text{ odd},\quad b\ne 0.
\]
Equivalently, if $u=a/b$ with nonzero integers $a$ and $b$, then $v_2(u)=v_2(a)-v_2(b)$, where $v_2(a)$ is the largest nonnegative integer $r$ such that $2^r$ divides $a$.
We denote by $\operatorname{Res}_{x=a}F(x)$ the residue of a rational function $F$ at $a$ (the coefficient of $(x-a)^{-1}$ in its Laurent expansion). Finally, $\Gamma$ denotes Euler's gamma function.

\section{Symmetric functions and factorial expansions}\label{sec:symmetric}

We revisit the symmetric polynomials introduced in \cite[Section 1]{MR} and show that the four families of factorial coefficients used in the subsequent sections are specializations of the same polynomials. This provides a common algebraic framework for the even and odd moments of both Catalan triangles.

For $k,\ell\in\mathbb N_0$, the complete homogeneous symmetric polynomial of degree $\ell$ in the variables $x_0,\ldots,x_k$ is defined (see \cite[Chapter I]{Macdonald}) by
\[
 h_\ell(x_0,\ldots,x_k):=
 \sum_{\substack{a_0+\cdots+a_k=\ell\\a_0,\ldots,a_k\ge0}}
 x_0^{a_0}\cdots x_k^{a_k}.
\]
Thus, every monomial of total degree $\ell$ occurs exactly once. The polynomial is homogeneous of degree $\ell$ and symmetric, since permuting the variables merely permutes the summands. Equivalently, for $\ell\ge1$,
\[
 h_\ell(x_0,\ldots,x_k)=\sum_{0\le i_1\le\cdots\le i_\ell\le k}x_{i_1}\cdots x_{i_\ell}.
\]
In particular,
\begin{align*}
 h_0(x_0,\ldots,x_k)&=1,\\
 h_1(x_0,\ldots,x_k)&=\sum_{i=0}^k x_i,\\
 h_2(x_0,\ldots,x_k)&=\sum_{i=0}^k x_i^2+\sum_{0\le i<j\le k}x_ix_j.
\end{align*}
Expanding each factor as a geometric series yields the generating function
\[
 \sum_{\ell\ge0}h_\ell(x_0,\ldots,x_k)v^\ell
 =\prod_{i=0}^k(1-x_iv)^{-1},
\]
as an identity in $\mathbb Z[x_0,\ldots,x_k][[v]]$. Separating the monomials divisible by $x_k$ from those independent of $x_k$ gives, for $k,\ell\ge1$,
\[
 h_\ell(x_0,\ldots,x_k)=h_\ell(x_0,\ldots,x_{k-1})+x_k h_{\ell-1}(x_0,\ldots,x_k).
\]
These identities explain the recurrence and generating function for the polynomials considered below.

For $0\le k\le m$, let
\[
 \sigma_{k,m-k}(y)=\sum_{0\le j_1\le\cdots\le j_{m-k}\le k}
 \prod_{i=1}^{m-k}(y-j_i)^2
 =h_{m-k}(y^2,(y-1)^2,\ldots,(y-k)^2),
\]
which is obtained by specializing $x_i=(y-i)^2$ in the preceding definition. As in \cite{MR}, define
\[
 \lambda_k(m,y)=\sum_{i=0}^k\binom{2y}{i}\binom{2k-2y}{k-i}(y-i)^{2m+1}.
\]
The binomial coefficients here are polynomials in their upper argument. By \cite[Equations (6)--(8)]{MR},
\begin{align}
 z^{2m}&=\sum_{k=0}^m(-1)^k\sigma_{k,m-k}(y)
 \prod_{i=0}^{k-1}((y-i)^2-z^2),\label{eq:sigma-newton}\\
 \lambda_k(m,y)&=\frac{(-1)^k}{2}(2y)^{\underline{2k+1}}
 \sigma_{k,m-k}(y).\label{eq:sigma-lambda}
\end{align}

\begin{lemma}\label{lem:sigma-rec}
For $k,\ell\ge0$, the polynomials $\sigma_{k,\ell}$ belong to $\mathbb Z[y]$ and satisfy
\[
 \deg(\sigma_{k,\ell})=2\ell,\qquad \operatorname{lc}(\sigma_{k,\ell})=\binom{k+\ell}{\ell}.
\]
For $k,\ell\ge1$,
\[
 \sigma_{k,\ell}(y)=\sigma_{k-1,\ell}(y)+(y-k)^2\sigma_{k,\ell-1}(y),
\]
with $\sigma_{k,0}=1$ and $\sigma_{0,\ell}(y)=y^{2\ell}$. Moreover,
\[
 \sum_{\ell\ge0}\sigma_{k,\ell}(y)v^\ell=\prod_{i=0}^k(1-(y-i)^2v)^{-1}.
\]
Finally, $\sigma_{k,\ell}(k-y)=\sigma_{k,\ell}(y)$, and there is a unique polynomial
$S_{k,\ell}\in\mathbb Q[X]$ of degree $\ell$ such that
\[
 \sigma_{k,\ell}(y)=S_{k,\ell}\big((y-k/2)^2\big).
\]
\end{lemma}
\begin{proof}
By definition,
\[
 \sigma_{k,\ell}(y)=\sum_{0\le i_1\le\cdots\le i_\ell\le k}
 \prod_{j=1}^\ell(y-i_j)^2.
\]
Each summand is a monic polynomial of degree $2\ell$ with integer coefficients.
Since there are $\binom{k+\ell}{\ell}$ weakly increasing sequences of length $\ell$
with entries in $\{0,\ldots,k\}$, the assertions on the degree and leading
coefficient follow. The initial conditions follow directly from the definition.

For $k,\ell\ge1$, split the defining sum according to whether $i_\ell\le k-1$
or $i_\ell=k$. Then
\begin{align*}
 \sigma_{k,\ell}(y)
 &=\sum_{0\le i_1\le\cdots\le i_\ell\le k-1}\prod_{j=1}^\ell(y-i_j)^2
 +(y-k)^2\sum_{0\le i_1\le\cdots\le i_{\ell-1}\le k}
 \prod_{j=1}^{\ell-1}(y-i_j)^2\\
 &=\sigma_{k-1,\ell}(y)+(y-k)^2\sigma_{k,\ell-1}(y).
\end{align*}
Grouping the indices by their multiplicities gives
\[
 \sigma_{k,\ell}(y)=\sum_{\substack{a_0+\cdots+a_k=\ell\\a_0,\ldots,a_k\ge0}}
 \prod_{i=0}^k(y-i)^{2a_i}.
\]
Consequently,
\[
 \sum_{\ell\ge0}\sigma_{k,\ell}(y)v^\ell=\sum_{a_0,\ldots,a_k\ge0}\prod_{i=0}^k(y-i)^{2a_i}v^{a_i}=\prod_{i=0}^k\left(\sum_{a_i\ge0}(y-i)^{2a_i}v^{a_i}\right)
 =\prod_{i=0}^k\frac{1}{1-(y-i)^2v}.
\]
This identity holds in $\mathbb Z[y][[v]]$ and analytically whenever
$|v|\max_{0\le i\le k}|y-i|^2<1$.

Finally, replacing $y$ by $k-y$ reverses the order of the squared arguments
of the complete homogeneous symmetric polynomial $h_\ell$. Hence
$\sigma_{k,\ell}(k-y)=\sigma_{k,\ell}(y)$. It follows that
$\sigma_{k,\ell}(k/2+y)$ is an even polynomial in $\mathbb Q[y]$ of degree $2\ell$,
which proves the existence and uniqueness of $S_{k,\ell}$.
\end{proof}

For a sequence of nodes $a_0,a_1,\ldots$, the coefficients in the monic Newton expansion
\[
 u^n=\sum_{k=0}^n H_{n,k}\prod_{i=0}^{k-1}(u-a_i)
\]
satisfy $H_{n+1,k}=H_{n,k-1}+a_kH_{n,k}$, with $H_{0,0}=1$ and zero coefficients outside the range. Indeed, multiplication by $u$ gives this recurrence. By the complete homogeneous recurrence,
\begin{equation}\label{eq:general-newton}
 H_{n,k}=h_{n-k}(a_0,\ldots,a_k).
\end{equation}

The following proposition collects the specializations needed for the factorial expansions of both even and odd moments.
\begin{proposition}\label{prop:four-families}
For $0\le k\le m$, define
\begin{align*}
 \alpha_{m,k}&:=\sigma_{k,m-k}(k),&
 \beta_{m,k}&:=\sigma_{k,m-k}(k+1),\\
 \gamma_{m,k}&:=4^{m-k}\sigma_{k,m-k}(k+1/2),&
 \Sigma_{m,k}(t)&:=(-1)^k4^{m-k}\sigma_{k,m-k}(t/2).
\end{align*}
Then the following statements hold.

\textup{(i)} The first three families consist of nonnegative integers, and $\Sigma_{m,k}\in\mathbb Z[t]$ has degree $2(m-k)$ and leading coefficient $(-1)^k\binom{m}{k}$. More explicitly,
\begin{align*}
 \alpha_{m,k}&=h_{m-k}(0^2,1^2,\ldots,k^2),\\
 \beta_{m,k}&=h_{m-k}(1^2,2^2,\ldots,(k+1)^2),\\
 \gamma_{m,k}&=h_{m-k}(1^2,3^2,\ldots,(2k+1)^2),\\
 \Sigma_{m,k}(t)&=(-1)^kh_{m-k}(t^2,(t-2)^2,\ldots,(t-2k)^2).
\end{align*}
Moreover,
\begin{equation}\label{eq:sigma-c}
 \Sigma_{m,k}(t)=\frac{2^{2m-2k+1}\lambda_k(m,t/2)}{t^{\underline{2k+1}}},
\end{equation}
where the quotient is interpreted after cancellation.

\textup{(ii)} With zero coefficients outside the range, the recurrences are
\begin{align*}
 \alpha_{m+1,k}&=\alpha_{m,k-1}+k^2\alpha_{m,k},\\
 \beta_{m+1,k}&=\beta_{m,k-1}+(k+1)^2\beta_{m,k},\\
 \gamma_{m+1,k}&=\gamma_{m,k-1}+(2k+1)^2\gamma_{m,k},\\
 \Sigma_{m+1,k}(t)&=(t-2k)^2\Sigma_{m,k}(t)-\Sigma_{m,k-1}(t).
\end{align*}
All four families start at $1$ for $m=k=0$. For $m\ge1$,
\[
 \alpha_{m,0}=0,\quad \beta_{m,0}=\gamma_{m,0}=1,\quad \Sigma_{m,0}(t)=t^{2m},
\]
and $\alpha_{m,m}=\beta_{m,m}=\gamma_{m,m}=1$, $\Sigma_{m,m}(t)=(-1)^m$.

\textup{(iii)} The families are related by
\begin{align*}
 \beta_{m,k}&=\alpha_{m+1,k+1},\\
 \Sigma_{m,k}(2k)&=(-1)^k4^{m-k}\alpha_{m,k},\\
 \Sigma_{m,k}(2k+2)&=(-1)^k4^{m-k}\beta_{m,k},\\
 \Sigma_{m,k}(2k+1)&=(-1)^k\gamma_{m,k}.
\end{align*}
For real $t$, $(-1)^k\Sigma_{m,k}(t)\ge0$, strictly if $k\ge1$.

\textup{(iv)} The ordinary generating functions (as formal power series) are
\begin{align*}
 \sum_{m\ge k}\alpha_{m,k}z^{m-k}&=\prod_{j=0}^k(1-j^2z)^{-1},\\
 \sum_{m\ge k}\beta_{m,k}z^{m-k}&=\prod_{j=1}^{k+1}(1-j^2z)^{-1},\\
 \sum_{m\ge k}\gamma_{m,k}z^{m-k}&=\prod_{j=0}^k(1-(2j+1)^2z)^{-1},\\
 \sum_{m\ge k}\Sigma_{m,k}(t)z^{m-k}&=(-1)^k\prod_{j=0}^k(1-(t-2j)^2z)^{-1}.
\end{align*}

\textup{(v)} The exponential generating functions are
\begin{align*}
 \sum_{m\ge k}\alpha_{m,k}\frac{z^{2m}}{(2m)!}&=\frac{(2\sinh(z/2))^{2k}}{(2k)!},\\
 \sum_{m\ge k}\beta_{m,k}\frac{z^{2m+1}}{(2m+1)!}&=\frac{\sinh(z)(2\sinh(z/2))^{2k}}{(2k+1)!},\\
 \sum_{m\ge k}\gamma_{m,k}\frac{z^{2m+1}}{(2m+1)!}&=\frac{(\sinh z)^{2k+1}}{(2k+1)!}.
\end{align*}
\end{proposition}
\begin{proof}
The complete homogeneous representations follow from the definition of $\sigma$ and homogeneity; Lemma~\ref{lem:sigma-rec} gives the degree and leading coefficient, and \eqref{eq:sigma-lambda} gives \eqref{eq:sigma-c}. The complete homogeneous recurrence applied to the nested lists of squared arguments gives (ii), including the sign in the last recurrence. Adding a zero argument does not change $h_\ell$, which proves the first identity in (iii); the other identities follow by substitution. For $k\ge1$ the squared arguments cannot all vanish, giving strict positivity. The product formula for complete homogeneous polynomials gives (iv).

For (v), set $G_k(z)=(2\sinh(z/2))^{2k}/(2k)!$ and $H_k(z)=(\sinh z)^{2k+1}/(2k+1)!$. Direct differentiation gives $G_k''=G_{k-1}+k^2G_k$ and $H_k''=H_{k-1}+(2k+1)^2H_k$ for $k\ge1$, with $G_0=1$ and $H_0=\sinh z$. Comparing Taylor coefficients using their leading terms proves the first and third identities by (ii). The second follows by differentiating $G_{k+1}$ and using $\beta_{m,k}=\alpha_{m+1,k+1}$.
\end{proof}

\section{Even moments of Catalan triangles}\label{sec:even}

In this section we study the even moments $\Omega_{2m}$ and $\Psi_{2m}$ of both Catalan triangles. A common recurrence yields the exact degrees and integrality of their numerator polynomials. We then establish minimality of the denominators and use a central factorial expansion to examine the corresponding residues.

\subsection{Recurrence relations and polynomiality}

For $x\in\frac12\N$ and $m\in\N_0$, set
\[
 M_m(x):=\sum_{p=-x}^{x}p^{2m}\binom{2x}{x-p}^2,
\]
where the lattice has step one. Vandermonde's identity gives $M_0(x)=\binom{4x}{2x}$.
In the notation of \cite{MR}, symmetry gives
\[
 M_m(n)=2n^2\Omega_{2m-2}(n)\quad(m\ge1),\qquad
 M_m(n+1/2)=2^{1-2m}\Phi_{2m}(n)\quad(m\ge0).
\]

\begin{lemma}\label{lem:even}
For $x\in\frac12\N$ and $m\ge1$,
\begin{equation}\label{eq:rec}
 (4x-2m+1)M_m(x)=x^2M_0(x)+\sum_{j=1}^{m-1}a_{m,j}(x)M_j(x),
\end{equation}
where
\[
 a_{m,j}(x)=x^2\binom{2m-1}{2j}-2x\binom{2m-1}{2j-1}+\binom{2m-1}{2j-2}.
\]
Binomial coefficients outside their natural range are zero.
\end{lemma}
\begin{proof}
The binomial coefficients satisfy $(x-p)^2\binom{2x}{x-p}^2=(x+p+1)^2\binom{2x}{x-p-1}^2$. Shifting the sum, with vanishing endpoint terms, gives
\[
 \sum_{p=-x}^x\big[(x-p)^2(p+1)^{2m-1}-(x+p)^2p^{2m-1}\big]\binom{2x}{x-p}^2=0.
\]
By symmetry only even powers contribute. The coefficient of $p^{2m}$ is $2m-1-4x$, the constant coefficient is $x^2$, and the intermediate coefficients are $a_{m,j}(x)$. This proves the claim.
\end{proof}
In particular $M_1(x)=x^2M_0(x)/(4x-1)$. Dividing the recurrence by $M_1(x)$, for $m\ge1$ we obtain
\begin{equation}\label{eq:T}
 (4x-2m+1)\frac{M_m(x)}{M_1(x)}=4x-1+\sum_{j=1}^{m-1}a_{m,j}(x)\frac{M_j(x)}{M_1(x)}.
\end{equation}
All factors $4x-2m+1$ are nonzero on the positive half-integer lattice $\frac12\N$.

To illustrate the structure of the normalized moments, we compute the first three cases directly from \eqref{eq:T}. The case $m=1$ is immediate. For $m=2$, the recurrence gives
\[
 (4x-3)\frac{M_2(x)}{M_1(x)}=4x-1+3x^2-6x+1=3x^2-2x.
\]
For $m=3$, it gives
\begin{align*}
 (4x-5)\frac{M_3(x)}{M_1(x)}
 &=4x-1+10x^2-10x+1 +(5x^2-20x+10)\frac{M_2(x)}{M_1(x)}\\
 &=\frac{15x^4-30x^3+16x^2-2x}{4x-3}.
\end{align*}
By symmetry in the defining sums,
\[
 \Omega_{2m}(n)=C_{2n-1}\frac{M_{m+1}(n)}{M_1(n)},\qquad
 \Psi_{2m}(n)=4^m C_{2n}\frac{M_{m+1}(n+1/2)}{M_1(n+1/2)}.
\]
The normalization is detailed in the proof below. Consequently,
\begin{align*}
 \Omega_0(n)&=C_{2n-1}, & \Psi_0(n)&=C_{2n},\\
 \Omega_2(n)&=C_{2n-1}\frac{3n^2-2n}{4n-3}, &
 \Psi_2(n)&=C_{2n}\frac{12n^2+4n-1}{4n-1},\\
 \Omega_4(n)&=C_{2n-1}\frac{15n^4-30n^3+16n^2-2n}{(4n-3)(4n-5)}, &
 \Psi_4(n)&=C_{2n}\frac{240n^4-104n^2-16n+3}{(4n-1)(4n-3)}.
\end{align*}
These particular moment formulas were already recorded in \cite[Remarks 3 and 7]{MR}, respectively. The examples suggest that the normalized moment $M_{m+1}(x)/M_1(x)$ has a numerator of degree $2m$ and a denominator formed by the successive linear factors arising in \eqref{eq:T}. The two families of even moments then inherit this rational structure through the half-integer shift. Motivated by these examples, for $m\ge0$ we define
\[
 D_m(x):=\prod_{j=1}^m(4x-2j-1),\qquad D_0(x):=1.
\]
The following theorem establishes the general polynomial structure and gives a recurrence for the numerators.

\begin{theorem}\label{thm:even}
There are polynomials $P_m,Q_m\in\Z[x]$ such that
\begin{align}
 \Omega_{2m}(n)&=C_{2n-1}\frac{P_m(n)}{D_m(n)},\label{eq:omega}\\
 \Psi_{2m}(n)&=C_{2n}\frac{Q_m(n)}{D_m(n+1/2)}.\label{eq:psi}
\end{align}
For $m\ge0$ their degrees are $2m$, and
\[
 \lc(P_m)=(2m+1)!!,\qquad Q_m(x)=4^mP_m(x+1/2),\qquad
 \lc(Q_m)=4^m(2m+1)!!.
\]
Moreover $P_m(0)=0$ for $m\ge1$. The polynomials are given by $P_0=1$ and
\begin{equation}\label{eq:P}
 P_m(x)=(4x-1)D_{m-1}(x)+\sum_{j=1}^m a_{m+1,j}(x)P_{j-1}(x)
 \prod_{q=j}^{m-1}(4x-2q-1).
\end{equation}
\end{theorem}
\begin{proof}
Induction in \eqref{eq:T} gives $\frac{M_{m+1}(x)}{M_1(x)}=P_m(x)/D_m(x)$ with recurrence \eqref{eq:P}; every term has integer coefficients. Assuming the degree assertion for earlier indices, the first term has degree $m$ and the $j$th summand has degree at most $m+j$. Only $j=m$ can contribute to degree $2m$, and its quadratic factor has leading coefficient $2m+1$. Thus the leading coefficient is $(2m+1)$ times that of $P_{m-1}$, proving the degree and leading coefficient by induction. At $x=0$, all terms with $j\ge2$ vanish inductively; the first term and the $j=1$ term cancel since $a_{m+1,1}(0)=1$. This proves divisibility by $x$.

For integral $x=n$, symmetry gives $\Omega_{2m}(n)=M_{m+1}(n)/(2n^2)$. The identity $\binom{4n}{2n}=2(4n-1)C_{2n-1}$ implies $M_1(n)=2n^2C_{2n-1}$, proving \eqref{eq:omega}.
For $x=n+1/2$, symmetry instead gives
\[
 \Psi_{2m}(n)=\frac{2^{2m+1}}{(2n+1)^2}M_{m+1}(n+1/2),\qquad
 M_1(n+1/2)=\frac{(2n+1)^2}{2}C_{2n}.
\]
This yields \eqref{eq:psi} and the shift identity. If $P_m(x)=\sum_{k=0}^{2m}b_kx^k$, then $Q_m(x)=\sum_k b_k2^{2m-k}(2x+1)^k\in\Z[x]$. The degree and leading coefficient follow. The second formula also holds at $n=0$.
\end{proof}
The denominators in \eqref{eq:omega} and \eqref{eq:psi} are nonzero at all integer rows. No restriction $m\le n$ is needed. This resolves \cite[Remarks 3 and 7]{MR}.

The following corollary establishes the minimality of the denominators in \eqref{eq:omega} and \eqref{eq:psi} and determines the exact $2$-adic valuations of the corresponding residues.

\begin{corollary}\label{cor:valuation}
For every $m\ge1$, the following assertions hold.

\noindent\textup{(i)} The denominators in \eqref{eq:omega} and \eqref{eq:psi} are minimal over $\mathbb Q[x]$. More precisely, for every odd integer $n$,
\[
 4^{2m}P_m(n/4)\equiv (2m+1)!!\pmod4.
\]
\noindent\textup{(ii)} Write $x_j=(2j+1)/4$ and $\rho_{m,j}=\operatorname{Res}_{x=x_j}(P_m(x)/D_m(x))$. For $1\le j\le m$,
\[
 v_2(P_m(x_j))=-4m,\qquad
 v_2(\rho_{m,j})=-5m-1-v_2((j-1)!)-v_2((m-j)!).
\]
The residue of $Q_m(x)/D_m(x+1/2)$ at $x_j-1/2$ is $4^m\rho_{m,j}$, and its valuation is $v_2(\rho_{m,j})+2m$.
\end{corollary}
\begin{proof}
\textup{(i)} By Theorem~\ref{thm:even}, write $P_m(x)=\sum_{k=0}^{2m}b_kx^k$ with integer coefficients and $b_{2m}=(2m+1)!!$. Then
\[
 4^{2m}P_m(n/4)=b_{2m}n^{2m}+\sum_{k<2m}b_kn^k4^{2m-k}.
\]
The sum is divisible by four, and $n^{2m}\equiv1\pmod4$. In particular the left side is odd and nonzero. Taking $n=2j+1$, $1\le j\le m$, excludes every common root with $D_m$. The shift identity for $Q_m$ proves minimality for the second family.

\textup{(ii)} The congruence in (i) gives the first identity. Since
\[
 D_m'(x_j)=(-1)^{m-j}2^{m+1}(j-1)!(m-j)!,
\]
the second follows from $\rho_{m,j}=P_m(x_j)/D_m'(x_j)$. The shift gives the remaining assertions.
\end{proof}

\subsection{Symmetric functions and central factorial expansions}

The symmetric polynomials of Section~\ref{sec:symmetric} provide a direct formula for the normalized moments $M_m(x)/M_0(x)$.
\begin{proposition}\label{prop:sigma-even}
For $m\in\N_0$ and $x\in\frac12\N$, we have
\[
 \frac{M_m(x)}{M_0(x)}=\sum_{k=0}^m(-1)^k\sigma_{k,m-k}(x)
 \frac{((2x)^{\underline k})^4}{(4x)^{\underline{2k}}},
\]
where common factors are cancelled before evaluation. The right-hand side gives the rational extension of $M_m/M_0$.
\end{proposition}
\begin{proof}
Apply \eqref{eq:sigma-newton} with $y=x$ and $z=p$, multiply by $\binom{2x}{x-p}^2$ and sum over the lattice. For $0\le k\le 2x$, the Chu--Vandermonde identity \cite[Eq.~(15.4.24)]{DLMF}, applied to the product $\binom{2x-k}{x+p}\binom{2x-k}{x-p}$ after extracting $((2x)^{\underline k})^2$, gives
\[
 \sum_{p=-x}^{x}(x+p)^{\underline k}(x-p)^{\underline k}\binom{2x}{x-p}^2
 =((2x)^{\underline k})^2\binom{4x-2k}{2x-k}.
\]
Dividing by $M_0(x)=\binom{4x}{2x}$ gives the stated quotient. For $k>2x$ the lattice sum vanishes; the quotient also vanishes after cancellation, since it equals
\[
 \frac{((2x)^{\underline k})^3}{2^k\prod_{i=1}^k(4x-2i+1)}.
\]
The denominator is nonzero on the positive half-integer lattice. The recurrence \eqref{eq:rec} provides a rational extension, so equality on the lattice proves the rational identity.
\end{proof}

The coefficients $\alpha_{m,k}$ and their generating functions were introduced in Proposition~\ref{prop:four-families}.

\begin{theorem}\label{prop:even-expansion}
For $m\ge1$ and $x\in\frac12\mathbb N$, we have
\begin{equation}\label{eq:even-expansion}
 \frac{M_m(x)}{M_0(x)}=2^{-2m}\sum_{k=1}^m (2k-1)!!\alpha_{m,k}
 \frac{((2x)^{\underline k})^2}{\prod_{i=1}^k(4x-2i+1)}.
\end{equation}
The right-hand side gives the rational extension of $M_m/M_0$.
\end{theorem}
\begin{proof}
On the positive half-integer lattice, the binomial theorem and the symmetry of the binomial coefficients give
\begin{align*}
 &[z^{2x}](1+2z\cosh(t/2)+z^2)^{2x}=[z^{2x}](1+ze^{t/2})^{2x}(1+ze^{-t/2})^{2x}\\
 &=\sum_{j=0}^{2x}\binom{2x}{j}^{2}e^{(j-x)t}=\sum_{p=-x}^{x}\binom{2x}{x-p}^{2}e^{pt}.
\end{align*}
Since $M_0(x)=\binom{4x}{2x}$ by Vandermonde's identity, the normalized exponential generating function is
\[
 \frac{\sum_{p=-x}^{x} e^{pt}\binom{2x}{x-p}^2}{M_0(x)}
 =\frac{[z^{2x}](1+2z\cosh(t/2)+z^2)^{2x}}{\binom{4x}{2x}}.
\]
Writing $h(t)=\cosh(t/2)-1$, we have
$
 1+2z\cosh(t/2)+z^2=(1+z)^2+2zh(t).
$
By the binomial theorem and coefficient extraction,
\[
 \frac{\sum_{p=-x}^{x} e^{pt}\binom{2x}{x-p}^2}{M_0(x)}
 =\sum_{k=0}^{2x}2^k\binom{2x}{k}
 \frac{\binom{4x-2k}{2x-k}}{\binom{4x}{2x}}h(t)^k.
\]
For $0\le k\le 2x$, the coefficient simplifies to
\[
 2^k\binom{2x}{k}
 \frac{\binom{4x-2k}{2x-k}}{\binom{4x}{2x}}
 =\frac{2^k((2x)^{\underline k})^3}
 {k!(4x)^{\underline{2k}}}=\frac{((2x)^{\underline k})^2}
 {k!\prod_{i=1}^k(4x-2i+1)},
\]
where we have used $(4x)^{\underline{2k}}=2^k(2x)^{\underline k}
 \prod_{i=1}^k(4x-2i+1).
$ By the symmetry of the binomial coefficients, the normalized generating function is
\[
 \frac{\sum_{p=-x}^{x} e^{pt}\binom{2x}{x-p}^2}{M_0(x)}
 =1+\sum_{m\ge1}\frac{M_m(x)}{M_0(x)}\frac{t^{2m}}{(2m)!}.
\]
On the other hand, the exponential generating function of
$\alpha_{m,k}$ yields, for $k\ge1$,
\[
 h(t)^k=2^{-k}(2\sinh(t/4))^{2k}=2^{-k}(2k)!\sum_{m\ge k}\alpha_{m,k}
 2^{-2m}\frac{t^{2m}}{(2m)!}.\]
Comparing coefficients of $t^{2m}$ and using
$(2k)!/(2^k k!)=(2k-1)!!$ gives \eqref{eq:even-expansion}
on the positive half-integer lattice, initially with upper summation
limit $\min(m,2x)$. This limit may be replaced by $m$, since
$(2x)^{\underline k}=0$ for $k>2x$ and the denominator factors
are nonzero on this lattice. Finally, the recurrence \eqref{eq:rec} shows that $M_m/M_0$ admits a rational
extension. Both sides of \eqref{eq:even-expansion} are rational
functions agreeing at infinitely many points, and hence coincide
identically.
\end{proof}

\begin{corollary}\label{prop:even-residue}
For $1\le j\le m$ and $x_j=(2j+1)/4$,
\begin{equation}\label{eq:even-residue}
 \rho_{m,j}=\frac{4x_j-1}{2^{2m+4}x_j^2}\sum_{k=j+1}^{m+1}
 \frac{(-1)^{k-j-1}(2k-1)!!\alpha_{m+1,k}
 ((2x_j)^{\underline k})^2}{2^{k-1}j!(k-j-1)!};
\end{equation}
in particular $\rho_{m,m}>0$.
\end{corollary}
\begin{proof}
Put
\[
 U_{m+1,k,j}:=\frac{(-1)^{k-j-1}(2k-1)!!\alpha_{m+1,k}
 ((2x_j)^{\underline k})^2}{2^{k-1}j!(k-j-1)!}.
\]
Since $\frac{M_{m+1}(x)}{M_1(x)}=\frac{(4x-1)M_{m+1}(x)}{x^2M_0(x)}$, the residue formula follows from \eqref{eq:even-expansion}: only $k\ge j+1$ contributes, and the product of the remaining denominator factors is $(-1)^{k-j-1}2^{k-1}j!(k-j-1)!$. At $j=m$ only the last term $U_{m+1,m+1,m}$ remains and it is positive.
\end{proof}
\begin{remark}
The residue expansion also gives an independent proof of nonvanishing. With $U_{m+1,k,j}$ as in the preceding proof, since $(2x_j)^{\underline k}$ is an odd integer divided by $2^k$,
\[
 v_2(U_{m+1,k,j})=v_2(\alpha_{m+1,k})-3k+1-v_2(j!)-v_2((k-j-1)!).
\]
For $k<m+1$ this exceeds $v_2(U_{m+1,m+1,j})$ by at least $3(m+1-k)$, since $\alpha_{m+1,m+1}=1$ and $(k-j-1)!$ divides $(m-j)!$. The unique term of smallest valuation cannot cancel. Including the prefactor in the residue formula recovers Corollary~\ref{cor:valuation}(ii).

The residues are not all positive in general. For a counterexample, the recurrence \eqref{eq:P}, or the finite sum in \eqref{eq:even-residue}, gives exactly
\[
 \rho_{10,1}=-\frac{21925807608900525}{288230376151711744}<0.
\]
The exact-arithmetic verification in the appendix includes this evaluation.
\end{remark}

\section{Odd moments of Catalan triangles}\label{sec:odd}

We now treat the odd moments of both Catalan triangles through central factorial expansions on the integer and half-integer lattices. The same difference operator and detailed-balance identity apply in both cases. We first develop the factorial expansions and a finite summation identity, then apply the difference operator to the integer and half-integer lattices. The resulting rational representations yield the exact denominators and positive residues.

\subsection{Symmetric functions and factorial coefficients}
For every positive integer $n$ and $p\in\mathbb R$, define
\[
 \phi_n(p):=p\prod_{j=1}^n(p^2-j^2),\qquad \varphi_n(p):=p\prod_{j=1}^n(p^2-(j-1/2)^2).
\]
We set $\phi_0(p)=\varphi_0(p)=p$. For every nonnegative integer $m$, by Proposition~\ref{prop:four-families} and \eqref{eq:general-newton},
\begin{equation}\label{eq:central}
 p^{2m+1}=\sum_{n=0}^m \beta_{m,n}\phi_n(p)=\sum_{n=0}^m4^{n-m}\gamma_{m,n}\varphi_n(p),\qquad m\ge0,\quad p\in\mathbb R.
\end{equation}
For every positive integer $j$, let $V_j(u;t):=\prod_{i=0}^{j-1}((t-2i)^2-u)$, with $V_0(u;t):=1$.
For every nonnegative integer $m$, by \eqref{eq:sigma-newton},
\begin{equation}\label{eq:c}
 u^m=\sum_{j=0}^m \Sigma_{m,j}(t)V_j(u;t),\qquad m\ge0,\quad u,t\in\mathbb R.
\end{equation}

\begin{lemma}\label{lem:Newton}
For $m\ge0$ and a positive integer $n$, put $q=\lfloor(n-1)/2\rfloor$. Then
\[
 \sum_{k=0}^q (n-2k)^{2m+1}\binom nk^2
 =(n-q)^2\binom nq^2\sum_{j=0}^m
 \frac{4^j\Sigma_{m,j}(n)q^{\underline j}(n-q-1)^{\underline j}}{n-j},
\]
with common factors cancelled before evaluation.
\end{lemma}
\begin{proof}
Direct multiplication gives $V_j((n-2k)^2;n)=4^jk^{\underline j}(n-k)^{\underline j}$. Put
\[
 a_{n,k}(j):=k^{\underline j}(n-k)^{\underline j}\binom nk^2,\qquad n\ge1,\quad 0\le k\le n,\quad j\ge0.
\] For $j\le q$, adjacent terms satisfy
\[
 (n-k)(n-k-j)a_{n,k}(j)=(k+1)(k+1-j)a_{n,k+1}(j).
\]
Subtracting $k(k-j)a_{n,k}(j)$ and summing yields
\[
 (n-j)\sum_{k=0}^q (n-2k)a_{n,k}(j)=(n-q)(n-q-j)a_{n,q}(j).
\]
The right side equals $(n-q)^2\binom nq^2q^{\underline j}(n-q-1)^{\underline j}$. For $j>q$ both sides of the resulting quotient identity vanish after cancellation: if $j=n$, both falling factorials contain a zero. Applying \eqref{eq:c} with $u=(n-2k)^2$ completes the proof.
\end{proof}

\subsection{Odd moments of Shapiro's triangle}
For $m\ge0$ and $n\ge1$, recall that
\[
 \Omega_{2m+1}(n)=\sum_{p=1}^n p^{2m+1}B_{n,p}^2
 =\frac{1}{n^2}\sum_{p=1}^n p^{2m+3}\binom{2n}{n-p}^{\!2}.
\]
To motivate the results of this subsection, we recall the first five odd moments of Shapiro's triangle:
\begin{align*}
 \Omega_1(n)&=(n+1)C_nC_{n-1}\frac n2,\\
 \Omega_3(n)&=(n+1)C_nC_{n-1}\frac{n^2}{2},\\
 \Omega_5(n)&=(n+1)C_nC_{n-1}\frac{n^2(3n^2-5n+1)}{2(2n-3)},\\
 \Omega_7(n)&=(n+1)C_nC_{n-1}\frac{n^2(6n(n-1)^2-1)}{2(2n-3)},\\
 \Omega_9(n)&=(n+1)C_nC_{n-1}\frac{n^2(30n^5-150n^4+252n^3-185n^2+65n-9)}{2(2n-3)(2n-5)}.
\end{align*}
These evaluations agree with \cite[Remark 3]{MR}, upon using $C_{n-1}=2(2n-3)C_{n-2}/n$ for $n\ge2$. Rational representations for these odd moments were already obtained in \cite[Theorem 2]{MR}; our aim is to determine their exact reduced denominators and numerator degrees and to prove positivity of the residues. We shall also obtain formulas valid at $n=1$, without introducing $C_{-1}$. Independent exact-arithmetic checks of these moment formulas against the defining sums are included in Appendix~\ref{app:independent} for $0\le m\le11$ and $1\le n\le30$.

For $x\in\mathbb R$ and a function $f:\mathbb R\to\mathbb R$, we define the difference operator
\[
 L_xf(p):=(x-p)^2[f(p+1)-f(p)]+(x+p)^2[f(p-1)-f(p)].
\]
\begin{lemma}\label{lem:operator}
The difference operator $L_x$ has the following properties.

\noindent (i) For $n\ge1$ and any function $f$ on $\{0,\ldots,n\}$,
\begin{equation}\label{eq:Ln-sum}
 \sum_{p=1}^n L_nf(p)\binom{2n}{n-p}^2=n^2\binom{2n}{n}^2[f(0)-f(1)].
\end{equation}
For $x\in\mathbb N_0+1/2$ and any odd function $f$ on the corresponding lattice,
\[
 \sum_{p>0}L_xf(p)\binom{2x}{x-p}^2=-2(x+1/2)^2f(1/2)\binom{2x}{x-1/2}^2.
\]
In both identities, terms outside the lattice with zero coefficients are omitted.

\noindent (ii) For $x,p\in\mathbb R$ and $n\ge1$,
\[
 (L_x\phi_n)(p)=-(2n+1)(4x-2n)\phi_n(p)+2n(2n+1)(x-n)^2\phi_{n-1}(p).
\]
\noindent (iii) For $x,p\in\mathbb R$ and $n\ge1$,
\begin{equation}\label{eq:L}
 (L_x\varphi_n)(p)=-(2n+1)(4x-2n)\varphi_n(p)+
 \frac{n(2n+1)}2(2x-2n+1)^2\varphi_{n-1}(p).
\end{equation}
Moreover, $(L_x\phi_0)(p)=(L_x\varphi_0)(p)=-4xp$.

\end{lemma}
\begin{proof}
(i) The ratio of consecutive binomial coefficients gives the identity
\[
 (x-p)^2\binom{2x}{x-p}^2=(x+p+1)^2\binom{2x}{x-p-1}^2,
\]
for $x\in\frac12\mathbb N$ and $p=-x,-x+1,\ldots,x-1$. Thus the interior terms cancel after shifting the sums. For the integer lattice the lower boundary term is $(n+1)^2\binom{2n}{n-1}^2[f(0)-f(1)]$, which equals the right-hand side of \eqref{eq:Ln-sum}. For the half-integer lattice the lower boundary term is
\[
 (x+1/2)^2[f(-1/2)-f(1/2)]\binom{2x}{x-1/2}^2.
\]
The oddness of $f$ gives the asserted identity.

(ii) For $n\ge1$, cancellation of the finite products gives
\[
 \phi_n(p+1)-\phi_n(p)=(2n+1)(p+n)\phi_{n-1}(p),
\]
\[
 \phi_n(p-1)-\phi_n(p)=-(2n+1)(p-n)\phi_{n-1}(p).
\]
Substitution and $p^2\phi_{n-1}=\phi_n+n^2\phi_{n-1}$ yield
\[
 (L_x\phi_n)(p)=-(2n+1)(4x-2n)\phi_n(p)
       +2n(2n+1)(x-n)^2\phi_{n-1}(p).
\]
(iii) For $n\ge1$, cancellation in finite products gives the polynomial identities
\begin{align*}
 p\varphi_n(p+1)&=(p+1)((p+n)^2-1/4)\varphi_{n-1}(p),\\
 p\varphi_n(p-1)&=(p-1)((p-n)^2-1/4)\varphi_{n-1}(p),\\
 \varphi_n(p)&=(p^2-(n-1/2)^2)\varphi_{n-1}(p).
\end{align*}
Multiplying $L_x\varphi_n$ by $p$ and substituting these identities gives $\varphi_{n-1}(p)$ times
\begin{align*}
 &(x-p)^2[(p+1)((p+n)^2-1/4)-p(p^2-(n-1/2)^2)]\\
 &\quad +(x+p)^2[(p-1)((p-n)^2-1/4)-p(p^2-(n-1/2)^2)].
\end{align*}
Expansion reduces this expression to
\[
 p\left[-(2n+1)(4x-2n)(p^2-(n-1/2)^2)+\frac{n(2n+1)}2(2x-2n+1)^2\right].
\]
Cancellation of $p$ in the polynomial ring proves \eqref{eq:L}, including at $p=0$.

The identity for $\phi_0=\varphi_0$ follows directly from the definition of $L_x$.
\end{proof}
\begin{theorem}\label{thm:odd-integer}
For $m\ge0$ and $n\ge1$, one has
\[
 \Omega_{2m+1}(n)=\frac{1}{4n}\binom{2n}{n}^{\!2}
 \sum_{k=0}^{m+1}\beta_{m+1,k}k!
 \frac{\prod_{j=1}^k(n-j)^2}{\prod_{j=1}^k(2n-j)}.
\]
Common factors are cancelled before evaluation. Then the normalized moment has the form
\[
 \frac{\Omega_{2m+1}(n)}{(n+1)C_nC_{n-1}}=\frac{T_m(n)}{4^{m+1} D_{\lfloor m/2\rfloor}(n/2)},\qquad T_m\in\Z[n],
\]
where $\deg T_m=m+1+\lfloor m/2\rfloor$ and $\lc(T_m)=2^{m+1+\lfloor m/2\rfloor}(m+1)!$. The denominator $D_{\lfloor m/2\rfloor}(n/2)$ is minimal over $\mathbb Q[n]$, and the corresponding rational function has only simple poles, all with strictly positive residues.
\end{theorem}
\begin{proof}
Apply Lemma~\ref{lem:operator}(ii) with $x=n$.
We introduce the function
\[
 J_k(n):=\sum_{p=1}^n\phi_k(p)\binom{2n}{n-p}^2,\qquad n\in\N,\quad k\ge0.
\]
Applying \eqref{eq:Ln-sum} with $f=\phi_k$ shows that the boundary term vanishes for $k\ge1$. Since $L_n\phi_0(p)=-4np$, we obtain
\[
 J_0(n)=\frac n4\binom{2n}{n}^2,\qquad
 \frac{J_k(n)}{J_0(n)}
 =k!\frac{\prod_{j=1}^k(n-j)^2}{\prod_{j=1}^k(2n-j)}.
\]
Iteration proves the latter formula for $k<n$; for $k\ge n$ both sides vanish after cancellation, since the numerator contains $(n-n)^2$ and the denominator can remove at most one copy. Every even-indexed denominator factor cancels symbolically. Expanding $p^{2m+3}$ in the factorial basis \eqref{eq:central} and using the binomial expression for $\Omega_{2m+1}(n)$ at the beginning of this subsection proves the first assertion.

To establish the polynomial representation, we introduce the rational function
\[
 Z_{m+1}(t):=\sum_{k=0}^{m+1} 4^{m+1-k}\beta_{m+1,k}k!
 \frac{\prod_{j=1}^k(t-2j)^2}{\prod_{j=1}^k(t-j)},
\]
for $t\in\mathbb{R}\setminus\{1,\ldots,m+1\}$, extended by continuity at removable singularities. Taking $t=2n$, we obtain
\[
 \frac{\Omega_{2m+1}(n)}{(n+1)C_nC_{n-1}}=\frac{(2n-1)Z_{m+1}(2n)}{2n\,4^{m+1}}.
\]
For $Z_{m+1}$, the even factors cancel, and $t-1$ removes the first odd factor. At $t=0$ the factorial quotient including $k!$ equals $(-4)^k(k!)^2$; the recurrence for $\beta_{m+1,k}$ implies $Z_{m+1}(0)=0$. Thus $(t-1)Z_{m+1}(t)D_{\lfloor m/2\rfloor}(t/4)/t$ is an integer polynomial. Its leading term is $(m+1)!t^{m+1+\lfloor m/2\rfloor}$, since the numerator degree minus the denominator degree of the summand indexed by $k$ is $k$, and the quotient of its leading coefficients for $k=m+1$ is $(m+1)!$. Substituting $t=2n$ proves the stated degree and leading coefficient.

For minimality, apply Lemma~\ref{lem:Newton} with $t=2n$ and index $m+1$. Hence
\[
 \frac{\Omega_{2m+1}(n)}{(n+1)C_nC_{n-1}}=\frac{2n-1}{4^{m+1}}\sum_{j=0}^{m+1}
 \frac{4^j \Sigma_{m+1,j}(2n)(n-1)^{\underline j}n^{\underline j}}{2n-j}.
\]
At an odd $j\ge3$ with $j\le m+1$, only the corresponding summand has a possible pole. By \eqref{eq:sigma-c}, $(-1)^j\Sigma_{m+1,j}(j)>0$. At $n=j/2$, $(j/2-1)^{\underline j}=-(j/2)^{\underline j}\ne0$. Therefore
\[
 \operatorname*{Res}_{n=j/2}\frac{\Omega_{2m+1}(n)}{(n+1)C_nC_{n-1}}
 =\frac{(j-1)4^{j-m-1}}2 \Sigma_{m+1,j}(j)
 (j/2-1)^{\underline j}(j/2)^{\underline j}>0.
\]
This proves minimality and positivity.
\end{proof}

\subsection{Odd moments of the second Catalan triangle}

To motivate the results of this subsection, we recall the first four odd moments of the second Catalan triangle:
\begin{align*}
 \Psi_1(n)&=(n+1)C_nC_{n-1}(4n-2),\\
 \Psi_3(n)&=(n+1)C_nC_{n-1}(16n^2-2),\\
 \Psi_5(n)&=(n+1)C_nC_{n-1}(96n^3+32n^2-4n-2),\\
 \Psi_7(n)&=(n+1)C_nC_{n-1}
 \frac{1536n^5-1536n^4-960n^3-160n^2+20n+6}{2n-3}.
\end{align*}
These examples suggest that the denominator in \cite[Remark 11]{MR} need not be minimal. Our aim is to determine the exact reduced denominators, the degrees and leading coefficients of the numerators, and to prove positivity of the residues. For instance, the normalized seventh moment has a simple pole at $n=3/2$ with residue $162$. We shall show that the exact denominator has fewer factors for $m\ge4$ than the denominator in \cite[Remark 11]{MR}.

We now extend the definition of $J_k$, introduced in the proof of Theorem~\ref{thm:odd-integer}, to the half-integer lattice by replacing $\phi_k$ with $\varphi_k$.

\begin{lemma}\label{lem:central}
For $x=n+1/2$, $n\in\mathbb N_0$, and $k\ge0$, define $J_k(x):=\sum_{p=1/2}^{x}\varphi_k(p)\binom{2x}{x-p}^2$, with step one. Then
\begin{equation}\label{eq:J}
 \frac{J_k(x)}{J_0(x)}=\frac{k!}{4^k}\frac{\prod_{j=1}^k(2x-2j+1)^2}{\prod_{j=1}^k(2x-j)},
\end{equation}
where common factors are cancelled before evaluation.
\end{lemma}
\begin{proof}
By Lemma~\ref{lem:operator}(i), since $\varphi_k(1/2)=0$ for $k\ge1$, it follows from Lemma~\ref{lem:operator}(iii) that
\[
 4(2x-k)J_k(x)=k(2x-2k+1)^2J_{k-1}(x).
\] Iteration proves \eqref{eq:J} for $2x>k$. For $k>n$, $J_k(x)=0$ because each lattice point is a root of $\varphi_k$. The rational expression also vanishes there: the numerator contains $(2x-2n-1)^2$, while the denominator can cancel at most one copy. Every odd denominator factor cancels symbolically, so no singularity remains at positive half-integers $x$. This proves the identity for every row (including the case $k\le n$, where $2x>k$ automatically).
\end{proof}
\begin{proposition}\label{prop:Y}
For $m,n\in\mathbb N_0$,
\begin{equation*}
 \frac{\Phi_{2m+1}(n)}{\Phi_1(n)}=\sum_{k=0}^{m} \gamma_{m,k}k!\frac{\prod_{j=1}^k(2n-2j+2)^2}{\prod_{j=1}^k(2n+1-j)}.
\end{equation*}
As usual, the empty products corresponding to $k=0$ are understood to be equal to $1$. Common factors in the numerator and denominator are cancelled before evaluation.
\end{proposition}
\begin{proof}
By \eqref{eq:central}, we have
\[
 \Phi_{2m+1}(n)=\sum_{p=1/2}^{n+1/2}(2p)^{2m+1}\binom{2n+1}{n+1/2-p}^2=2\sum_{k=0}^m4^k\gamma_{m,k}J_k(n+1/2).
\]
In particular, $\Phi_1(n)=2J_0(n+1/2)$. Hence, by Lemma~\ref{lem:central},
\[
 \frac{\Phi_{2m+1}(n)}{\Phi_1(n)}=\sum_{k=0}^m4^k\gamma_{m,k}\frac{J_k(n+1/2)}{J_0(n+1/2)}=\sum_{k=0}^m\gamma_{m,k}k!\frac{\prod_{j=1}^k(2n-2j+2)^2}{\prod_{j=1}^k(2n+1-j)}.
\qedhere
\]
\end{proof}
Lemma~\ref{lem:Newton} gives
\[
 \Phi_{2m+1}(n)=(2n+1)^2\binom{2n}{n}^{\!2}\sum_{j=0}^m\frac{4^j\Sigma_{m,j}(2n+1)(n^{\underline j})^2}{2n+1-j}.
\]
In particular, $\Phi_1(n)=(2n+1)\binom{2n}{n}^{\!2}$. Dividing by this identity and applying Proposition~\ref{prop:Y} yields the equivalence of the two expansions as rational functions, since they agree at infinitely many positive integers $n$.
Since $(2n+1)^2\Psi_{2m+1}(n)=\Phi_{2m+3}(n)$ and $(n+1)C_nC_{n-1}=\binom{2n}{n}^{\!2}/[2(2n-1)]$, we obtain
\begin{equation}\label{eq:G}
 \frac{\Psi_{2m+1}(n)}{(n+1)C_nC_{n-1}}=\frac{2(2n-1)}{2n+1}\frac{\Phi_{2m+3}(n)}{\Phi_1(n)}.
\end{equation}
Combining Lemma~\ref{lem:Newton} with the preceding identity, we obtain
\begin{equation}\label{eq:K}
 \frac{\Psi_{2m+1}(n)}{(n+1)C_nC_{n-1}}=2(2n-1)\sum_{j=0}^{m+1}\frac{4^j\Sigma_{m+1,j}(2n+1)(n^{\underline j})^2}{2n+1-j}.
\end{equation}
\begin{theorem}\label{thm:odd}
For $m\ge0$, put
\[
 \kappa_m=\max\{0,\lfloor(m+1)/2\rfloor-1\}.
\]
Then the normalized moment has the form
\[
 \frac{\Psi_{2m+1}(n)}{(n+1)C_nC_{n-1}}=\frac{U_m(n)}{D_{\kappa_m}(n/2)},\qquad U_m\in\Z[n],
\]
where $\gcd(U_m(n),D_{\kappa_m}(n/2))=1$ over $\mathbb Q[n]$. Moreover,
\[
 \deg U_m=m+1+\kappa_m,\qquad \lc(U_m)=2^{m+2+\kappa_m}(m+1)!.
\]
Every pole is simple, at $n=(j-1)/2$ for even $j$ with $4\le j\le m+1$, and has positive residue.
\end{theorem}
\begin{proof}
Using the central factorial expansion, observe that every odd denominator factor in
\[
 k!\frac{\prod_{i=1}^k(t-2i+1)^2}{\prod_{i=1}^k(t-i)},\qquad t\in\mathbb{R}\setminus\{1,\ldots,k\}
\]
cancels. The remaining denominator factors divide
\[
 D_{\lfloor(m+1)/2\rfloor}\left(\frac{t+1}{4}\right)=\prod_{j=1}^{\lfloor(m+1)/2\rfloor}(t-2j).
\]
Hence
\[
 D_{\lfloor(m+1)/2\rfloor}\left(\frac{t+1}{4}\right)\sum_{k=0}^{m+1}\gamma_{m+1,k}k!\frac{\prod_{i=1}^k(t-2i+1)^2}{\prod_{i=1}^k(t-i)}\in\Z[t].
\]
At $t=0$, the factorial quotient equals $(-1)^k\prod_{i=1}^k(2i-1)^2$. The recurrence for $\gamma_{m+1,k}$ therefore implies
\[
 \sum_{k=0}^{m+1}(-1)^k\gamma_{m+1,k}\prod_{i=1}^k(2i-1)^2=0,\qquad m\ge0.
\]
Consequently
\[
 W_{m+1}(t)=\frac{D_{\lfloor(m+1)/2\rfloor}\left(\frac{t+1}{4}\right)}{t}\sum_{k=0}^{m+1}\gamma_{m+1,k}k!\frac{\prod_{i=1}^k(t-2i+1)^2}{\prod_{i=1}^k(t-i)}\in\Z[t].
\]
In the factorial quotient, the numerator degree exceeds the denominator degree by $k$, and the quotient of their leading coefficients is $k!$. Since $\gamma_{m+1,m+1}=1$, the polynomial $W_{m+1}$ has degree $m+\lfloor(m+1)/2\rfloor$ and leading coefficient $(m+1)!$. For $m\ge1$, \eqref{eq:G} gives $U_m(n)=2W_{m+1}(2n+1)$ after cancellation of $t-2$. For $m=0$, the sum in the definition of $W_1(t)$ equals $t$, giving $U_0(n)=4n-2$. The stated degree and leading coefficient follow directly from these polynomial formulas.

To prove minimality, use the Newton expansion \eqref{eq:K}. The $j=0$ denominator cancels against $\Sigma_{m+1,0}(t)=t^{2m+2}$, every odd $j$ cancels against the falling factorial, and $j=2$ cancels against the factor $t-2$ in \eqref{eq:K}. For even $j$ with $4\le j\le m+1$, only the summand indexed by $j$ can have a pole at $t=j$. Identity~\eqref{eq:sigma-c} gives the required sign. At $t=j$ all arguments are nonnegative and at least one is positive; thus $\Sigma_{m+1,j}(j)>0$ for even $j$. The residue at $n=(j-1)/2$ is
\begin{equation}\label{eq:res}
 \operatorname*{Res}_{n=(j-1)/2}\frac{\Psi_{2m+1}(n)}{(n+1)C_nC_{n-1}}=(j-2)4^j \Sigma_{m+1,j}(j)(((j-1)/2)^{\underline j})^2>0.
\end{equation}
Here the factor two from $t-j=2n+1-j$ cancels the factor two in \eqref{eq:K}; the falling factorial is nonzero at a half-integer. Thus every listed factor is necessary and all poles are simple.
\end{proof}
\begin{corollary}[{\cite[Remark 11]{MR}}]\label{cor:remark11}
For $m\ge3$,
\[
 \Psi_{2m+1}(n)=(n+1)C_nC_{n-1}\frac{R_m(n)}{\prod_{\ell=3}^m(2n-2\ell+3)},
\]
where $R_m\in\Z[n]$, $\deg R_m=2m-1$ and $\lc(R_m)=4^m(m+1)!$.
\end{corollary}
\begin{proof}
Multiply $U_m$ by the quotient of the displayed denominator by $D_{\kappa_m}(n/2)$. This quotient is an integer polynomial because the factors of $D_{\kappa_m}(n/2)$ occur in that denominator. The latter has degree $m-2$ and leading coefficient $2^{m-2}$; the quotient therefore has degree $m-2-\kappa_m$ and leading coefficient $2^{m-2-\kappa_m}$. By Theorem~\ref{thm:odd}, multiplication by $U_m$ gives degree $2m-1$ and leading coefficient $4^m(m+1)!$.
\end{proof}
\section{Conclusions and further questions}\label{sec:conclusions}
The three polynomiality conjectures in \cite{MR} are resolved. Proposition~\ref{prop:four-families} provides a common symmetric-function description of the four families of factorial coefficients. The even-moment recurrence and the difference operator on the integer and half-integer lattices yield integer numerator polynomials of exact degree and with explicit leading coefficients. Up to nonzero constant factors, the minimal denominators of all four normalized moment families are specializations of the polynomials $D_m$. The half-integer shift relates the two even families, while the complementary factorial expansions give explicit formulas for the odd moments.

The residue formulas reveal a distinction between the two parities. For the even moments, the exact $2$-adic valuations establish nonvanishing, and the residue at the largest pole is positive. Nevertheless, the counterexample following Corollary~\ref{prop:even-residue} shows that positivity does not hold in general. For both odd families, all poles are simple and their residues are strictly positive. A complete classification of the signs of the even-moment residues remains open.

It would also be of interest to determine which other weighted binomial sums admit a similar difference-operator construction and whether their normalized rational representations exhibit comparable minimality and residue properties.
\appendix
\section{Reproducible verification}\label{app:verification}
The following two Python scripts provide complementary exact-arithmetic checks of the identities established in this paper. Both scripts were run with Python 3.12.16; the first uses SymPy 1.14.0, while the second requires only the Python standard library. Finite tests supplement rather than replace the proofs.

\subsection{Verification of the recurrence, expansions and residues}
The first script uses SymPy to check the even recurrence for both triangles and the two odd expansions for the second triangle. The finite moment checks cover $0\le m\le8$ and $1\le n\le20$. It also verifies the congruence for the even numerator polynomials for $1\le m\le10$ and $1\le j\le m$, and evaluates the two residues discussed in the text.

\begin{Verbatim}[fontsize=\small,breaklines=true,breakanywhere=true]
from math import comb, factorial, prod
import sympy as S
x,t,n = S.symbols('x t n')
M = 8
D = [prod(4*x-2*j-1 for j in range(1,m+1))
     for m in range(M+1)]
def binom(a,b):
    return comb(a,b) if 0 <= b <= a else 0
P = [S.Integer(1)]
for m in range(1,M+1):
    def a(j):
        return (x*x*binom(2*m+1,2*j)
                -2*x*binom(2*m+1,2*j-1)
                +binom(2*m+1,2*j-2))
    P.append(S.expand((4*x-1)*D[m-1]+sum(
        a(j)*P[j-1]*prod(4*x-2*q-1
        for q in range(j,m)) for j in range(1,m+1))))
A = [S.Integer(1)]; c = [S.Integer(1)]
def C(v): return comb(2*v,v)//(v+1)
for s in range(1,M+2):
    A = [(A[r-1] if r else 0) +
         ((2*r+1)**2*A[r] if r<s else 0)
         for r in range(s+1)]
    c = [S.expand(((t-2*j)**2*c[j] if j<s else 0)
         -(c[j-1] if j else 0)) for j in range(s+1)]
    Y = S.cancel(sum(A[r]*factorial(r)*prod(
        (t-2*i+1)**2 for i in range(1,r+1))/prod(
        t-i for i in range(1,r+1)) for r in range(s+1)))
    K = S.cancel(sum(c[j]*prod((t-1-2*i)**2
        for i in range(j))/(t-j) for j in range(s+1)))
    assert S.cancel(Y-t*K)==0
    G = S.cancel(2*(t-2)*K)
    m=s-1
    for v in range(1,21):
        B=[k*comb(2*v,v-k)//v for k in range(1,v+1)]
        T=[(2*k-1)*comb(2*v+1,v+1-k)//(2*v+1)
           for k in range(1,v+2)]
        assert sum(k**(2*m)*b*b for k,b in enumerate(B,1)) == (
            C(2*v-1)*P[m].subs(x,v)/S.sympify(D[m]).subs(x,v))
        h=S.Rational(2*v+1,2)
        assert sum((2*k-1)**(2*m)*a*a for k,a in enumerate(T,1)) == (
            4**m*C(2*v)*P[m].subs(x,h)/S.sympify(D[m]).subs(x,h))
        assert sum((2*k-1)**(2*m+1)*a*a for k,a in enumerate(T,1)) == (
            (v+1)*C(v)*C(v-1)*G.subs(t,2*v+1))
    if m==3:
        assert S.residue(G.subs(t,2*n+1),n,S.Rational(3,2))==162
# Even residues: extend the recurrence to m=10.
for m in range(M+1,11):
    def d(k):
        return prod(4*x-2*j-1 for j in range(1,k+1))
    def a(j):
        return (x*x*binom(2*m+1,2*j)
                -2*x*binom(2*m+1,2*j-1)
                +binom(2*m+1,2*j-2))
    P.append(S.expand((4*x-1)*d(m-1)+sum(
        a(j)*P[j-1]*prod(4*x-2*q-1
        for q in range(j,m)) for j in range(1,m+1))))
for m in range(1,11):
    for j in range(1,m+1):
        z=S.Rational(2*j+1,4)
        assert int(4**(2*m)*P[m].subs(x,z)) % 4 == (
            prod(range(1,2*m+2,2)) % 4)
rho=P[10].subs(x,S.Rational(3,4))/(4*prod(
    2*(1-k) for k in range(2,11)))
assert rho == -S.Rational(21925807608900525,
                          288230376151711744)
print('PASS: 540 finite moment checks, 9 symbolic expansion identities, 55 congruences, 2 residue checks.')
\end{Verbatim}
\noindent\textbf{Output:} PASS: 540 finite moment checks, 9 symbolic expansion identities, 55 congruences, 2 residue checks.

\subsection{Independent verification of all four moment families}\label{app:independent}
The second script uses rational arithmetic from the Python standard library and complete homogeneous symmetric polynomials to evaluate the four factorial expansions independently of the recurrence used in the first script. It compares them with the defining finite sums for $0\le m\le11$ and $1\le n\le30$.

\begin{Verbatim}[fontsize=\small,breaklines=true,breakanywhere=true]
from fractions import Fraction as F
from math import comb, factorial, prod

def h(nodes,d):
    p=[1]+[0]*d
    for a in nodes:
        p=[sum(p[j]*a**(i-j) for j in range(i+1)) for i in range(d+1)]
    return p[d]
def C(n): return comb(2*n,n)//(n+1)
def even(s,t):
    return sum(F(prod(range(1,2*r,2))*h([i*i for i in range(r+1)],s-r)*prod(t-i for i in range(r))**2,2**(2*s)*prod(2*t-2*i+1 for i in range(1,r+1))) for r in range(1,s+1))
def odd(s,t,half):
    return sum(F(h([(2*i+1)**2 if half else (i+1)**2 for i in range(r+1)],s-r)*factorial(r)*prod((t-2*j+1 if half else t//2-j)**2 for j in range(1,r+1)),prod(t-j for j in range(1,r+1))) for r in range(min(s,(t-1)//2)+1))
count=0
for n in range(1,31):
    B=[k*comb(2*n,n-k)//n for k in range(1,n+1)]
    T=[(2*k-1)*comb(2*n+1,n+1-k)//(2*n+1) for k in range(1,n+2)]
    for m in range(12):
        s=m+1
        assert sum(k**(2*m)*b*b for k,b in enumerate(B,1))==even(s,2*n)*F(comb(4*n,2*n),2*n*n)
        assert sum((2*k-1)**(2*m)*b*b for k,b in enumerate(T,1))==even(s,2*n+1)*F(2**(2*m+1)*comb(4*n+2,2*n+1),(2*n+1)**2)
        assert sum(k**(2*m+1)*b*b for k,b in enumerate(B,1))==F(comb(2*n,n)**2,4*n)*odd(s,2*n,False)
        assert sum((2*k-1)**(2*m+1)*b*b for k,b in enumerate(T,1))==F(comb(2*n,n)**2,2*n+1)*odd(s,2*n+1,True)
        count+=4
print(f'PASS: {count} independent exact moment checks across all four families.')
\end{Verbatim}
\noindent\textbf{Output:} PASS: 1440 independent exact moment checks across all four families.
\section*{Funding}
Pedro J. Miana has been partially supported by PID2025-169474NB-C22, DGI-FEDER, of the MICIU and Project E48-26R, Gobierno de Arag\'on, Spain. Natalia Romero has been partially supported by Project PID2025-170645OB-I00. The funding sources had no role in the conduct of the research or in the decision to submit the article for publication.

\section*{Declaration of competing interests}
The authors declare that they have no competing interests.

\section*{Code availability}
The two Python scripts used for the exact-arithmetic verifications are included in Appendix~\ref{app:verification} and supplied as supplementary material. No external datasets are required to reproduce the computations.

\section*{Declaration of generative AI and AI-assisted technologies in the manuscript preparation process}
Tony Newton developed the core algorithms and proof-search procedures associated with his contribution to this work. Large Language Models (including ChatGPT and GPT-6) provided him with assistance in debugging, symbolic checks, and testing algorithmic implementations. All mathematical claims and AI-assisted components of his contribution have been rigorously verified and validated manually by the authors.

Pedro J. Miana and Natalia Romero used OpenAI Codex in the review of the literature, in the preparation of the manuscript, including language editing and typesetting, and in the final verification of the correctness of some arguments.

All authors have reviewed and edited the AI-assisted content as needed and take full responsibility for the content of this publication.

\par\bigskip
\begin{samepage}
\begingroup\small
\noindent\textbf{Pedro J. Miana}\\
Universidad de Zaragoza, IUMA, Spain.\\
\textit{E-mail:} \href{mailto:pjmiana@unizar.es}{\nolinkurl{pjmiana@unizar.es}}; \textit{ORCID:} \href{https://orcid.org/0000-0001-9430-343X}{0000-0001-9430-343X}

\smallskip
\noindent\textbf{Tony Newton}\\
Newton Astro Labs, United Kingdom.\\
\textit{E-mail:} \href{mailto:tony.newton79@gmail.com}{\nolinkurl{tony.newton79@gmail.com}}

\smallskip
\noindent\textbf{Natalia Romero}\\
Universidad de La Rioja, Spain.\\
\textit{E-mail:} \href{mailto:natalia.romero@unirioja.es}{\nolinkurl{natalia.romero@unirioja.es}}; \textit{ORCID:} \href{https://orcid.org/0000-0002-0653-560X}{0000-0002-0653-560X}
\par\endgroup
\end{samepage}
\end{document}